\documentclass[11pt,reqno]{amsart}
\usepackage[letterpaper,textwidth=6.25in,textheight=8.85in,
            centering,headsep=16pt]{geometry}
\usepackage[T1]{fontenc}
\usepackage{lmodern,amssymb,mathtools,mathrsfs}
\usepackage{alltt}
\usepackage[expansion=false]{microtype}
\usepackage{xcolor}
\usepackage[hyphens]{url}
\usepackage[hidelinks,bookmarksnumbered=true,hypertexnames=false]{hyperref}
\usepackage{bookmark}
\hypersetup{
  pdftitle={On the algebraic independence of families of gamma derivatives},
  pdfauthor={Adrien Fradin and Abderrahim Bendahi},
  pdfsubject={Number theory},
  pdfkeywords={gamma function, algebraic independence, odd zeta values, Euler's constant}
}
\makeatletter
\def\l@section{\@tocline{1}{3pt}{0pt}{}{\bfseries}}
\def\l@subsection{\@tocline{2}{0pt}{1.7em}{3.3em}{}}
\makeatother
\bookmarksetup{depth=3}
\allowdisplaybreaks[2]
\numberwithin{equation}{section}

\newtheorem{theorem}{Theorem}[section]
\newtheorem{lemma}[theorem]{Lemma}
\theoremstyle{definition}
\newtheorem{problem}[theorem]{Problem}
\theoremstyle{remark}

\newcommand{\Q}{\mathbb Q}
\newcommand{\Z}{\mathbb Z}
\newcommand{\C}{\mathbb C}

\newcommand{\Qbar}{\overline{\mathbb Q}}
\newcommand{\cE}{\mathcal E}
\newcommand{\cO}{\mathcal O}
\newcommand{\bE}{\mathbf E}
\newcommand{\bO}{\mathbf O}
\newcommand{\bU}{\mathbf U}
\newcommand{\bV}{\mathbf V}
\newcommand{\FF}{\mathbb F}
\newcommand{\e}{\mathrm{e}}
\DeclareMathOperator{\ev}{ev}

\newcommand{\lean}[1]{\texttt{#1}}
\title[Algebraic independence of families of gamma derivatives]%
      {\large On the algebraic independence of families of gamma derivatives}
\author{Adrien Fradin}
\address{Institut Polytechnique de Paris}
\email{adrien.fradin@ip-paris.fr}
\author{Abderrahim Bendahi}
\address{ETH Z\"urich}
\email{abderrahim.bendahi@inf.ethz.ch}
\date{December 13, 2026}

\makeatletter
\let\article@title\@settitle
\renewcommand{\@settitle}{\global\topskip18pt\relax\article@title}
\g@addto@macro\@maketitle{\vskip-10pt}
\let\editiondate\@date
\let\@date\@empty
\renewcommand{\@setauthors}{%
  \begingroup\centering\large
  \author@andify\authors\authors\par
  \vskip 4pt\normalfont\normalsize\editiondate\par\endgroup}
\renewcommand{\paragraph}{\@startsection{paragraph}{4}%
  \z@{.5\baselineskip \@plus .25\baselineskip \@minus .15\baselineskip}%
  {-.5em}{\normalfont\bfseries\boldmath}}
\makeatother

\begin{document}
\begin{abstract}
We prove that the space of linear relations over $\Qbar$ among
$1,\Gamma'(1),\Gamma''(1),\ldots$ has dimension at most one.
At each positive integer we group the derivatives of $\Gamma$ of order at
least two by parity. Among all the resulting families, at most one is
algebraically dependent over $\Qbar$. Both theorems follow from OpenAI's
theorem on the algebraic independence of $\pi$ and the odd zeta values,
and neither assumes anything about the arithmetic nature of Euler's
constant. A Lean formalization of both theorems, relative to OpenAI's
theorem, accompanies the paper. We close with open problems, among them
the transcendence of Euler's constant.
\end{abstract}
\makeatletter
\begingroup
\let\uppercasenonmath\@gobble
\maketitle
\markboth{\shorttitle}{\shorttitle}
\endgroup
\makeatother

\section{Introduction}\label{sec:introduction}

The logarithm of the gamma function has the expansion
\begin{equation}\label{eq:loggamma}
 \log\Gamma(1-t)=\gamma t+\sum_{j\ge2}\frac{\zeta(j)}{j}\,t^j
 \qquad (|t|<1),
\end{equation}
where $\gamma$ is Euler's constant and the logarithm vanishes at $t=0$.
Euler's formula expresses every $\zeta(2j)$ as a rational multiple of
$\pi^{2j}$, and by OpenAI's theorem \cite[Theorem~1.1]{OpenAI} the numbers
\begin{equation}\label{eq:zeta}
 \pi,\ \zeta(3),\ \zeta(5),\ \zeta(7),\ \ldots
\end{equation}
are algebraically independent over the field $k=\Qbar$ of algebraic
numbers. This accounts for every coefficient of \eqref{eq:loggamma}
except the first: it is not known whether $\gamma$ is irrational
\cite{Lagarias}. What can we say about relations among the derivatives
of $\Gamma$ without knowing anything about $\gamma$?

\begin{theorem}[Linear relations at $1$]\label{thm:linear}
The space of finitely supported sequences $(c_n)_{n\ge0}$ in $k$
satisfying
\[
 c_0+\sum_{n\ge1}c_n\Gamma^{(n)}(1)=0
\]
has dimension at most one over $k$.
\end{theorem}

Equivalently, any two linear relations with algebraic coefficients among
$1,\Gamma'(1),\Gamma''(1),\ldots$ are proportional. For example
$\Gamma'(1)=-\gamma$, so $1$ and $\Gamma'(1)$ are related exactly when
$\gamma$ is algebraic, and the theorem shows that there is then no
further independent relation, of any order.

For polynomial relations the derivatives must first be sorted, because
there are too many of them. For an integer $a\ge1$, the $2N$ numbers
$\Gamma'(a),\ldots,\Gamma^{(2N)}(a)$ are polynomials with rational
coefficients in the $N+1$ numbers
$\gamma,\pi^2,\zeta(3),\zeta(5),\ldots,\zeta(2N-1)$, so they are
algebraically dependent as soon as $N\ge2$. The reflection formula makes
the coupling between derivatives of even and of odd order explicit
(Lemma~\ref{lem:reflection}). We therefore separate the two parities and
consider, for each integer $a\ge1$, the two families
\[
 \cE_a=\bigl(\Gamma^{(2n)}(a)\bigr)_{n\ge1},
 \qquad
 \cO_a=\bigl(\Gamma^{(2n+1)}(a)\bigr)_{n\ge1}.
\]
Thus $\cO_a$ starts with $\Gamma'''(a)$. An infinite family is
algebraically independent if every finite subfamily is.

\begin{theorem}[Parity families]\label{thm:parity}
Among the families $\cE_a$ and $\cO_a$, taken over all integers $a\ge1$
and both parities together, at most one is algebraically dependent
over $k$.
\end{theorem}

The theorem concerns independence within each family. For instance, if
$\cE_b$ is dependent for some $b$, then every $\cO_a$ is independent, and
so is every $\cE_a$ with $a\ne b$. We expect that there is no exceptional
family at all; see Section~\ref{sec:open}.

Both theorems use \cite[Theorem~1.1]{OpenAI} as a black box. It is our
only input beyond classical properties of the gamma function.

\paragraph{Idea of the proofs.}
We replace $\gamma$, $\zeta(2)$ and the odd zeta values by indeterminates
$X$, $T$ and $Z_3,Z_5,\ldots$. The Taylor coefficients of $\Gamma(a-t)$
become explicit polynomials in these variables, and an evaluation
homomorphism $\ev$ recovers their true values. By \eqref{eq:zeta},
evaluation is injective on polynomials that do not involve~$X$. Since
only one variable is out of control, the kernel of $\ev$ is a principal
ideal, and \emph{two irreducible polynomials that evaluate to zero are
associates} (Lemma~\ref{lem:associates}).
Theorem~\ref{thm:linear} follows because every linear combination of the
Taylor polynomials is irreducible, and combinations of different orders
are not associates. For Theorem~\ref{thm:parity}, two dependent families
give two irreducible polynomials, written in two different coordinate
systems, which are associates. We differentiate this identity along a
derivation adapted to the first coordinate system and compare orders of
growth at infinity in the second. The comparison rests on a positivity
property of the series $\sqrt{6w}/\sin\sqrt{6w}$.

\bigskip
\noindent\begin{minipage}{\linewidth}
\pdfbookmark[1]{Contents}{contents}
\tableofcontents
\end{minipage}
\par\medskip

\section{Taylor coefficients and evaluation}\label{sec:ring}

We express the derivatives of $\Gamma$ at positive integers as
polynomials in formal variables for $\gamma$, $\zeta(2)$ and the odd
zeta values.

\subsection{The even zeta values}
The product formula \cite[(5.8.2)]{DLMF} gives
\[
 \Gamma(1-t)=\e^{\gamma t}
   \prod_{m\ge1}\frac{\e^{-t/m}}{1-t/m}.
\]
Taking logarithms gives \eqref{eq:loggamma}, since for $|t|<1$ the
double series with terms $|t|^j/(jm^j)$, $j\ge2$, $m\ge1$, converges.
Put $\rho=\zeta(2)=\pi^2/6$ and
\begin{equation}\label{eq:C}
 C(w)=\frac{\sqrt{6w}}{\sin\sqrt{6w}}\in\Q[[w]].
\end{equation}
This is the inverse of the series $\sum_{n\ge0}(-6w)^n/(2n+1)!$, which
has rational coefficients and constant term one. Throughout, square
roots of power series with constant term one are chosen to have constant
term one.

\begin{lemma}[The series $C$]\label{lem:C}
The series $C$ has the following properties.
\begin{enumerate}
\item[\textup{(i)}] For $|t|<1$ we have $\Gamma(1-t)\Gamma(1+t)=C(\rho t^2)$.
\item[\textup{(ii)}] We have
 $C(w)=\exp\bigl(\sum_{j\ge1}\lambda_jw^j/j\bigr)$ with
 $\lambda_j=\zeta(2j)/\rho^j$. Each $\lambda_j$ is a positive rational
 number, and $\lambda_1=1$.
\item[\textup{(iii)}] The series $C$, $C'$ and $\sqrt C$ have strictly
 positive coefficients, and $C'(0)=1$.
\end{enumerate}
\end{lemma}

\begin{proof}
(i) The recurrence and reflection formulas
\cite[(5.5.1), (5.5.3)]{DLMF} give
$\Gamma(1-t)\Gamma(1+t)=\pi t/\sin\pi t$, which is $C(\rho t^2)$
because $6\rho=\pi^2$.

(ii) By \eqref{eq:loggamma} the odd powers of $t$ cancel in
$\log\Gamma(1-t)+\log\Gamma(1+t)$, which equals
$\sum_{j\ge1}\zeta(2j)t^{2j}/j=\sum_{j\ge1}\lambda_j(\rho t^2)^j/j$.
With (i) this proves the formula. Since $C$ has rational coefficients
and constant term one, so does its formal logarithm; hence
$\lambda_j\in\Q$. Clearly $\lambda_j>0$ and $\lambda_1=\zeta(2)/\rho=1$.

(iii) By (ii) the series $\log C$ and $\log\sqrt C=\frac12\log C$ have
positive coefficients in every positive degree, and exponentiation
preserves this property. Finally $C'(0)=\lambda_1=1$.
\end{proof}

\subsection{The polynomial ring}
To treat derivatives of order at most $2N$, fix $N\ge2$ and put
\[
 A_N=k[T,Z_3,Z_5,\ldots,Z_{2N-1}],\qquad R_N=A_N[X].
\]
The variables $Z_j$ are indexed by odd integers only. In
$R_N[t]/(t^{2N+1})$ set
\begin{equation}\label{eq:P}
 P(t)=\sqrt{C(Tt^2)}\,
 \exp\biggl(Xt+\sum_{i=1}^{N-1}\frac{Z_{2i+1}}{2i+1}\,t^{2i+1}\biggr),
 \qquad P_n=[t^n]P(t)\quad(0\le n\le 2N).
\end{equation}
For example $P_0=1$, $P_1=X$ and $P_2=(X^2+T)/2$. The polynomial $P_n$
does not depend on the choice of $N\ge n/2$. We give $X$, $T$ and $Z_j$
the weights $1$, $2$ and $j$, respectively. The \emph{evaluation map}
$\ev\colon R_N\to\C$ is the homomorphism of $k$-algebras that sends
$X$, $T$ and $Z_j$ to $\gamma$, $\rho$ and $\zeta(j)$.

\begin{lemma}[The Taylor polynomials]\label{lem:P}
Let $0\le n\le 2N$.
\begin{enumerate}
\item[\textup{(i)}] The polynomial $P_n$ has rational coefficients and is
 homogeneous of weight $n$.
\item[\textup{(ii)}] The monomial $X^n$ occurs in $P_n$ with coefficient
 $1/n!$. If $n=2m$ is even, the monomial $T^m$ occurs in $P_n$ with
 coefficient $[w^m]\sqrt{C(w)}>0$.
\item[\textup{(iii)}] We have
 \begin{equation}\label{eq:eval}
  \ev(P_n)=\frac{(-1)^n}{n!}\,\Gamma^{(n)}(1).
 \end{equation}
\end{enumerate}
\end{lemma}

\begin{proof}
(i) The substitution $X\mapsto\sigma X$, $T\mapsto\sigma^2T$,
$Z_j\mapsto\sigma^jZ_j$ turns $P(t)$ into $P(\sigma t)$.

(ii) Setting $T$ and all $Z_j$ equal to zero in \eqref{eq:P} leaves
$\e^{Xt}$. Setting $X$ and all $Z_j$ equal to zero leaves
$\sqrt{C(Tt^2)}$, whose coefficients are positive by
Lemma~\ref{lem:C}(iii).

(iii) By Lemma~\ref{lem:C}(ii) we have
$\exp\bigl(\sum_{j\ge1}\zeta(2j)t^{2j}/(2j)\bigr)=\sqrt{C(\rho t^2)}$.
Hence \eqref{eq:loggamma} gives, for $|t|<1$,
\[
 \Gamma(1-t)=\sqrt{C(\rho t^2)}\,
 \exp\biggl(\gamma t+\sum_{i\ge1}\frac{\zeta(2i+1)}{2i+1}\,t^{2i+1}\biggr).
\]
The terms with $2i+1>2N$ do not contribute to the coefficients of $t^n$
for $n\le 2N$, and the coefficient of $t^n$ in $\Gamma(1-t)$ is
$(-1)^n\Gamma^{(n)}(1)/n!$.
\end{proof}

For these Taylor coefficients and their shifts to positive integers see
also Rivoal~\cite[\S3]{Rivoal}.

\subsection{The evaluation ideal}\label{sec:eval}
The algebraic independence of the numbers \eqref{eq:zeta} enters only
through the next two lemmas.

\begin{lemma}[Injectivity]\label{lem:injective}
The restriction of\/ $\ev$ to $A_N$ is injective.
\end{lemma}

\begin{proof}
Let $f\in A_N$ be nonzero. Replacing $T$ by $Y^2/6$ for a new
indeterminate $Y$ gives a nonzero polynomial in $Y,Z_3,\ldots,Z_{2N-1}$,
and $\ev(f)$ is its value at $(\pi,\zeta(3),\ldots,\zeta(2N-1))$. This
value is nonzero by \eqref{eq:zeta}.
\end{proof}

\begin{lemma}[Associates]\label{lem:associates}
Let $S=R_N$, or let $S=R_N[f^{-1}]$ for some $f\in R_N$ with
$\ev(f)\ne0$, so that\/ $\ev$ extends to $S$. Then any two irreducible
elements of $S$ that evaluate to zero are associates in $S$.
\end{lemma}

\begin{proof}
Let $K_N$ be the fraction field of $A_N$. By Lemma~\ref{lem:injective}
we may identify $K_N$ with a subfield of $\C$, and $\ev$ extends to a
homomorphism $K_N[X]\to\C$ sending $X$ to $\gamma$. If its kernel is
zero, no nonzero element of $S$ evaluates to zero and there is nothing
to prove. Otherwise the kernel is generated by the minimal polynomial of
$\gamma$ over $K_N$. Clearing denominators and removing the content, we
obtain a generator $M\in A_N[X]=R_N$ that is primitive over the unique
factorization domain $A_N$. By Gauss's lemma,
\[
 (M)K_N[X]\cap R_N=(M)R_N .
\]
Hence the kernel of $\ev$ on $R_N$ is generated by $M$, and so is the
kernel of $\ev$ on $S$. Now let $q\in S$ be irreducible with
$\ev(q)=0$, and write $q=Ms$ with $s\in S$. Since $\ev(M)=0$, the
element $M$ is not a unit of $S$. Therefore $s$ is a unit, and every
such $q$ is an associate of $M$.
\end{proof}

\section{Proof of Theorem~\ref{thm:linear}}\label{sec:A}

\begin{lemma}[Irreducibility]\label{lem:irreducible}
Let $1\le n\le 2N$ and let $b_0,\ldots,b_n\in k$ with $b_n\ne0$. Then
the polynomial $L=\sum_{j=0}^n b_jP_j$ is irreducible in $R_N$.
\end{lemma}

\begin{proof}
For $n=1$ and $n=2$ we have $L=b_0+b_1X$ and
$L=b_0+b_1X+b_2(X^2+T)/2$. Let $n\ge3$ be odd. In \eqref{eq:P} the
variable $Z_n$ first occurs in the coefficient of $t^n$, through the
term $Z_nt^n/n$, so $L=(b_n/n)Z_n+L_0$ with $L_0$ free of $Z_n$. In
these three cases $L$ has degree one in one of the variables, with a
nonzero constant as leading coefficient. Such a polynomial is
irreducible.

Suppose now that $n=2m\ge4$. The variable $Z_{n-1}$ occurs in $P_{n-1}$
through the term $Z_{n-1}t^{n-1}/(n-1)$ of \eqref{eq:P}, and in $P_n$
only through the product of this term with $Xt$. Thus
\begin{equation}\label{eq:slope}
 L=\frac{b_nX+b_{n-1}}{n-1}\,Z_{n-1}+L_0,
 \qquad L_0\ \text{free of }Z_{n-1}.
\end{equation}
The first coefficient is irreducible, and we claim that it does not
divide $L_0$. By Lemma~\ref{lem:P}(i) every monomial of $L$ has weight
at most $n$. A monomial $X^iT^m$ has weight $i+n$, so among these
monomials only $T^m$ can occur in $L$, and it occurs only in $b_nP_n$.
By Lemma~\ref{lem:P}(ii), after the substitution $X=-b_{n-1}/b_n$ the
coefficient of $T^m$ in $L_0$ is therefore $b_n[w^m]\sqrt{C(w)}\ne0$.
This proves the claim. The two coefficients in \eqref{eq:slope} are
thus coprime, and $L$ is a primitive polynomial of degree one in
$Z_{n-1}$ over a unique factorization domain. Such a polynomial is
irreducible.
\end{proof}

\begin{proof}[Proof of Theorem~\ref{thm:linear}]
By \eqref{eq:eval}, the substitution $b_n=(-1)^nn!\,c_n$ identifies the
space in the statement with the space of finitely supported sequences
$(b_n)_{n\ge0}$ in $k$ such that $\sum_nb_n\ev(P_n)=0$. Suppose that this
space has dimension at least two. Take two linearly independent
relations and, if they have the same highest order, subtract a multiple
of one from the other. This gives nonzero relations $(b_j)$ and $(b'_j)$
with highest orders $n<n'$, that is, $b_n\ne0$, $b'_{n'}\ne0$, and
$b_j=0$ for $j>n$, $b'_j=0$ for $j>n'$. Since $P_0=1$, a nonzero
relation cannot be supported on the constant term alone, so $n\ge1$.

Choose $N$ with $n'\le 2N$. By Lemma~\ref{lem:irreducible} the
polynomials $L=\sum_jb_jP_j$ and $L'=\sum_jb'_jP_j$ are irreducible in
$R_N$, and both evaluate to zero. By Lemma~\ref{lem:associates} they are
associates. The only units of $R_N$ are the nonzero constants, so
$L'=cL$ with $c\in k^\times$. This is impossible. By
Lemma~\ref{lem:P} the monomial $X^{n'}$ occurs in $L'$ with coefficient
$b'_{n'}/n'!\ne0$, whereas every monomial of $L$ has weight at most
$n<n'$.
\end{proof}

\section{Proof of Theorem~\ref{thm:parity}}\label{sec:B}

Suppose that two distinct families among the $\cE_a$ and $\cO_a$ are
algebraically dependent. Fix $N\ge2$ such that each of the two satisfies
a nonzero polynomial relation over $k$ involving only derivatives of
order at most $2N$. We show that the two relations have a common factor
after localization (Section~\ref{sec:factor}), and we rule this out by
differentiation
(Sections~\ref{sec:derivations}--\ref{sec:end}).

\subsection{Coordinates at a positive integer}\label{sec:coords}
For an integer $a\ge1$ write
\[
 h_a=\sum_{\ell=1}^{a-1}\frac1\ell,\qquad
 x_a=X-h_a,\qquad
 g_a(t)=\prod_{\ell=1}^{a-1}\Bigl(1-\frac{t}{\ell}\Bigr).
\]
Put $u=t^2$ and $D_a(u)=g_a(t)g_a(-t)$, a polynomial in $u$ with rational
coefficients and $D_a(0)=1$. We split $g_aP$ into its even and odd parts,
\begin{equation}\label{eq:split}
 g_a(t)P(t)=E_a(u)+tO_a(u)\pmod {t^{2N+1}},
 \qquad
 E_a=\sum_{i=0}^{N}E_{a,i}u^i,\quad O_a=\sum_{i=0}^{N-1}O_{a,i}u^i .
\end{equation}
Thus $E_a$ is defined modulo $u^{N+1}$ and $O_a$ modulo $u^N$, with
coefficients in $R_N$. Since $\Gamma(a-t)=(a-1)!\,g_a(t)\Gamma(1-t)$,
Lemma~\ref{lem:P}(iii) gives
\begin{equation}\label{eq:shift}
 \ev\bigl([t^n]\,g_a(t)P(t)\bigr)
 =\frac{(-1)^n}{n!\,(a-1)!}\,\Gamma^{(n)}(a)
 \qquad(0\le n\le 2N).
\end{equation}
Up to nonzero rational factors, which do not affect algebraic
independence, the members of $\cE_a$ and $\cO_a$ of order at most $2N$
are therefore the values under $\ev$ of the entries of the tuples
\[
 \bE_a=(E_{a,1},\ldots,E_{a,N}),\qquad
 \bO_a=(O_{a,1},\ldots,O_{a,N-1}).
\]

\begin{lemma}[Reflection identity]\label{lem:reflection}
We have $E_{a,0}=1$, $O_{a,0}=x_a$ and
\begin{equation}\label{eq:reflection}
 E_a^2-uO_a^2=D_a(u)\,C(Tu)\pmod{u^{N+1}}.
\end{equation}
In particular $T=2E_{a,1}-x_a^2-[u]D_a$.
\end{lemma}

\begin{proof}
The constant and linear coefficients of $g_a(t)P(t)$ are $1$ and
$X-h_a$. Multiplying \eqref{eq:split} by its image under $t\mapsto-t$
gives $E_a^2-uO_a^2=g_a(t)g_a(-t)P(t)P(-t)$, and $P(t)P(-t)=C(Tt^2)$ by
\eqref{eq:P}. The formula for $T$ follows by comparing the coefficients
of $u$, since $C'(0)=1$.
\end{proof}

\begin{lemma}[Two coordinate systems]\label{lem:coords}
We have
\begin{equation}\label{eq:coords}
 R_N=k[X,T,\bO_a],\qquad
 R_N[x_a^{-1}]=k[x_a^{\pm1},\bE_a].
\end{equation}
In both cases the $N+1$ displayed generators are algebraically
independent over $k$.
\end{lemma}

\begin{proof}
Extracting coefficients in \eqref{eq:split} using \eqref{eq:P}, we
obtain
\begin{align*}
 O_{a,i}&=\frac{Z_{2i+1}}{2i+1}+U_{a,i} &&(1\le i\le N-1),\\
 E_{a,i}&=\frac{x_aZ_{2i-1}}{2i-1}+W_{a,i} &&(2\le i\le N),
\end{align*}
where each remainder involves only $X$, $T$ and the $Z_j$ with index
strictly smaller than the one displayed in its row. Solving successively
for $Z_3,Z_5,\ldots$ proves the first equality in \eqref{eq:coords}.
For the second we first recover $T$ from
Lemma~\ref{lem:reflection} and then solve for $Z_3,Z_5,\ldots$, which is
possible once $x_a$ is inverted. Finally, in both cases the displayed
$N+1$ elements generate the fraction field of $R_N$, which has
transcendence degree $N+1$ over $k$. They are therefore algebraically
independent.
\end{proof}

\subsection{A common irreducible factor}\label{sec:factor}
Let $\bU$ and $\bV$ be the tuples that correspond to the two dependent
families, at the integers $a$ and $b$ respectively. Exchanging the two
families if necessary, we may assume that $\bU=\bO_a$ whenever one of the
families is odd. We are thus in one of three cases:
\begin{enumerate}
\item[\textup{(I)}] $\bU=\bO_a$ and $\bV=\bO_b$, with $a\ne b$;
\item[\textup{(II)}] $\bU=\bO_a$ and $\bV=\bE_b$, where $a=b$ is allowed;
\item[\textup{(III)}] $\bU=\bE_a$ and $\bV=\bE_b$, with $a\ne b$.
\end{enumerate}
Put $S=R_N[x_a^{-1},x_b^{-1}]$. Evaluation extends to $S$, because
$\ev(x_a)=\gamma-h_a$ is nonzero: we have $0<\gamma<1$, whereas $h_a$ is
either zero or at least one.

\begin{lemma}[Unit identity]\label{lem:unit}
There are irreducible polynomials $F$ and $G$ over $k$ such that
$F(\bU)$ and $G(\bV)$ evaluate to zero and
\begin{equation}\label{eq:unit}
 F(\bU)=c\,x_a^r x_b^s\,G(\bV),
 \qquad c\in k^\times,\quad r,s\in\Z.
\end{equation}
\end{lemma}

\begin{proof}
By \eqref{eq:shift} and the choice of $N$, each of the two tuples
satisfies a nonzero polynomial relation over $k$ after evaluation.
Factoring these polynomials over $k$, we find irreducible factors $F$
and $G$ for which $F(\bU)$ and $G(\bV)$ evaluate to zero.

By Lemma~\ref{lem:coords}, $F(\bU)$ is a prime element of the coordinate
ring $R_N$ or $R_N[x_a^{-1}]$, since adjoining polynomial or Laurent
variables preserves primality. The same holds for $G(\bV)$. Under the
further localization to $S$, a prime element remains prime unless it
becomes a unit, and a unit of $S$ does not evaluate to zero. Hence
$F(\bU)$ and $G(\bV)$ are irreducible in $S$, and they are associates by
Lemma~\ref{lem:associates}. Since $R_N$ is factorial and $x_a$, $x_b$ are
irreducible, the units of $S$ are the elements $c\,x_a^rx_b^s$.
\end{proof}

\subsection{Two derivations}\label{sec:derivations}
Write $g_b/g_a=p(u)+tq(u)$ with $p,q\in\Q[[u]]$. Then $p(0)=1$,
$q(0)=h_a-h_b$, and \eqref{eq:split} gives
\begin{equation}\label{eq:change}
 E_b=pE_a+uqO_a,\qquad O_b=qE_a+pO_a.
\end{equation}
Interchanging $a$ and $b$ gives the inverse formulas, with series
$\tilde p,\tilde q$ such that $\tilde p(0)=1$. Let $\FF$ be the fraction
field of $R_N$. Derivations of $\FF$ act coefficientwise on truncated
power series in $u$, and we write $G_i$ for the partial derivative of $G$
with respect to its $i$th variable.

In cases (I) and (II), let $\delta$ be the derivation $\partial/\partial T$
of $\FF=k(X,T,\bO_a)$, which kills $X$ and the entries of $\bO_a$. It
kills $F(\bU)$ and the unit in \eqref{eq:unit}, so \eqref{eq:unit} gives
\begin{equation}\label{eq:deltaG}
 \sum_i G_i(\bV)\,\delta V_i=0.
\end{equation}
In case (III), let $\partial$ be the derivation $\partial/\partial x_a$
of $\FF=k(x_a,\bE_a)$, which kills the entries of $\bE_a$. Then
$\partial X=\partial x_a=\partial x_b=1$ and $\partial F(\bU)=0$, so
\eqref{eq:unit} gives
\begin{equation}\label{eq:partialG}
 \sum_{i=1}^N G_i(\bE_b)\,\partial E_{b,i}
 =-\Bigl(\frac{r}{x_a}+\frac{s}{x_b}\Bigr)G(\bE_b).
\end{equation}

\begin{lemma}[Derivatives of the coordinates at $b$]\label{lem:derivatives}
We have
\begin{align}
 \delta E_b&=\frac{p\,D_a\,u\,C'(Tu)}{2E_a}\pmod{u^{N+1}},
 &
 \delta O_b&=\frac{q\,D_a\,u\,C'(Tu)}{2E_a}\pmod{u^{N}},
 \label{eq:delta}\\
 \partial E_b&=uq\,\frac{x_a\,D_a\,C'(Tu)}{O_a}\pmod {u^{N+1}}.
 \label{eq:partial}
\end{align}
\end{lemma}

\begin{proof}
Since $\delta O_a=0$, applying $\delta$ to \eqref{eq:reflection} gives
$2E_a\,\delta E_a=D_a\,u\,C'(Tu)$, and $E_a$ is invertible because
$E_a(0)=1$. Now \eqref{eq:delta} follows by applying $\delta$ to
\eqref{eq:change}.

For \eqref{eq:partial}, Lemma~\ref{lem:reflection} gives
$\partial T=-2x_a$. Applying $\partial$ to \eqref{eq:reflection} and
cancelling $-2u$ gives $O_a\,\partial O_a=x_a\,D_a\,C'(Tu)$ modulo
$u^N$. The series $O_a$ is invertible because $O_a(0)=x_a$. Since
$\partial E_a=0$, \eqref{eq:change} gives $\partial E_b=uq\,\partial O_a$.
\end{proof}

\subsection{Comparison at infinity}\label{sec:infinity}
In each case we write $\FF=L(Y)$, where $Y$ is one of the coordinates at
$b$ and the field $L$, generated by the other coordinates, contains all
$G_i(\bV)$. For $f\in L(Y)$ let $\deg_Yf$ be the degree of the numerator
minus that of the denominator. If $\deg_Yf\le0$ we say that $f$ has a
finite limit as $Y\to\infty$. The limit is the value of $f$ at $1/Y=0$,
an element of $L$, and it is nonzero exactly when $\deg_Yf=0$. Limits are
compatible with sums and products, and with quotients whose denominator
has a nonzero limit. Limits of truncated power series are taken
coefficientwise.

For a truncated series $H(u)=\sum_iH_iu^i$ over $\FF$ and an integer
$e\ge1$, write $H(v/Y^e)=\sum_iH_iY^{-ei}v^i$. This substitution is
compatible with sums, products and inverses of series. We differentiate
with $u$ fixed, before substituting. Note that
\begin{equation}\label{eq:leading}
 \text{if }\ \lim_{Y\to\infty}Y^dH(v/Y^e)\ \text{ has a nonzero
 coefficient of }v^i,\ \text{ then }\ \deg_YH_i=ei-d.
\end{equation}

\begin{lemma}[Limits for an odd family at $b$]\label{lem:odd}
In case \textup{(I)} take $Y=T$ and $L=k(X,\bO_b)$. As $T\to\infty$,
\[
 E_b(v/T)\to\sqrt{C(v)},\qquad
 E_a(v/T)\to\sqrt{C(v)},\qquad
 T\,(\delta O_b)(v/T)\to q(0)\,v\frac{d}{dv}\sqrt{C(v)}.
\]
\end{lemma}

\begin{proof}
The coefficients of $O_b$ lie in $L$, so $(v/T)\,O_b(v/T)^2\to0$, and
$D_b(v/T)\to1$. By \eqref{eq:reflection} at $b$,
\[
 E_b(v/T)^2=D_b(v/T)\,C(v)+(v/T)\,O_b(v/T)^2\longrightarrow C(v).
\]
The coefficients of a power series are determined recursively by those
of its square, each step being a division by twice the constant term.
As $E_b(0)=1$, it follows that $E_b(v/T)\to\sqrt{C(v)}$. The inverse of
\eqref{eq:change} gives
$E_a(v/T)=\tilde p(v/T)E_b(v/T)+(v/T)\,\tilde q(v/T)O_b(v/T)$, which has
the same limit. Finally \eqref{eq:delta} gives
\[
 T\,(\delta O_b)(v/T)
 =\frac{q(v/T)\,D_a(v/T)\,v\,C'(v)}{2E_a(v/T)}
 \longrightarrow q(0)\,\frac{v\,C'(v)}{2\sqrt{C(v)}} .\qedhere
\]
\end{proof}

\begin{lemma}[Limits for an even family at $b$]\label{lem:even}
In cases \textup{(II)} and \textup{(III)} take $Y=X$ and $L=k(\bE_b)$,
and put $B(w)=(C(w)-1)/w$, so that $B(0)=1$. As $X\to\infty$,
\begin{gather*}
 \frac{T}{X^2}\to-1,\qquad
 E_b(v/X^2)\to1,\qquad E_a(v/X^2)\to1,\\
 \frac{O_b(v/X^2)}{X}\to\sqrt{B(-v)},\qquad
 \frac{O_a(v/X^2)}{X}\to\sqrt{B(-v)},
\end{gather*}
and
\begin{align*}
 X^2(\delta E_b)(v/X^2)&\longrightarrow \tfrac12\,v\,C'(-v)
       &&\text{in case \textup{(II)}},\\
 X^2(\partial E_b)(v/X^2)&\longrightarrow
       q(0)\,v\,\frac{C'(-v)}{\sqrt{B(-v)}}
       &&\text{in case \textup{(III)}}.
\end{align*}
\end{lemma}

\begin{proof}
The entries of $\bE_b$ lie in $L$ and $x_b=X-h_b$. Hence
$E_b(v/X^2)\to1$, and $T/X^2\to-1$ by Lemma~\ref{lem:reflection} at
$b$. In particular $C(Tv/X^2)\to C(-v)$ and $C'(Tv/X^2)\to C'(-v)$. By
\eqref{eq:reflection} at $b$,
\[
 v\,\Bigl(\frac{O_b(v/X^2)}{X}\Bigr)^{2}
 =E_b(v/X^2)^2-D_b(v/X^2)\,C(Tv/X^2)
 \longrightarrow 1-C(-v)=v\,B(-v).
\]
The constant term $x_b/X$ of $O_b(v/X^2)/X$ tends to one, so
$O_b(v/X^2)/X\to\sqrt{B(-v)}$ as in the proof of Lemma~\ref{lem:odd}.
The inverse of \eqref{eq:change} gives
\[
 E_a(v/X^2)=\tilde p\,E_b+\frac{v}{X}\,\tilde q\,\frac{O_b}{X}\to1,
 \qquad
 \frac{O_a(v/X^2)}{X}=\tilde q\,\frac{E_b}{X}+\tilde p\,\frac{O_b}{X}
 \to\sqrt{B(-v)},
\]
where all series on the right are evaluated at $v/X^2$. Finally
\eqref{eq:delta} and \eqref{eq:partial} give
\[
 X^2(\delta E_b)(v/X^2)
 =\frac{p\,D_a\,v\,C'(Tv/X^2)}{2E_a},
 \qquad
 X^2(\partial E_b)(v/X^2)
 =q\,\frac{x_a}{X}\cdot\frac{D_a\,v\,C'(Tv/X^2)}{O_a/X},
\]
with the same convention, and the stated limits follow.
\end{proof}

\subsection{Positivity}\label{sec:positivity}
The limits in Lemmas~\ref{lem:odd} and~\ref{lem:even} are useful only if
their coefficients do not vanish. For the first three this follows from
Lemma~\ref{lem:C}(iii). For the last one we need the following property
of the series $B(w)=(C(w)-1)/w$.

\begin{lemma}[Positivity]\label{lem:positivity}
The series $\sqrt B$ and $C'/\sqrt B$ have strictly positive
coefficients.
\end{lemma}

\begin{proof}
Since $C=1+wB$, we have $C'=B+wB'$ and therefore
\[
 \frac{C'(w)}{\sqrt{B(w)}}=
 \Bigl(1+2w\frac{d}{dw}\Bigr)\sqrt{B(w)}.
\]
So it suffices to treat $\sqrt B=\exp(\frac12\log B)$, and for this it
suffices to show that $\log B$ has positive coefficients in every
positive degree. From \eqref{eq:C} we obtain $B(\rho y)=C(\rho y)A(y)$,
where
\[
 A(y)=\frac{1-\sin(\pi\sqrt y)/(\pi\sqrt y)}{\rho y}
 =1+\sum_{n\ge1}(-1)^n a_n y^n,\qquad
 a_n=\frac{6\pi^{2n}}{(2n+3)!}.
\]
Write $yA'(y)/A(y)=\sum_{n\ge1}\ell_n y^n$. Multiplying by $A$ and
comparing coefficients gives
\[
 |\ell_n|\le n a_n+\sum_{j=1}^{n-1} a_j\,|\ell_{n-j}|.
\]
As $\pi^2<10$, we have $a_1<1/2$ and
$a_{j+1}/a_j=\pi^2/((2j+4)(2j+5))<1/4$ for $j\ge1$. Thus
$\sum_{j\ge1}a_j<2/3$ and $n a_n<1/4$ for $n\ge2$. Starting from
$|\ell_1|=a_1$, induction gives $|\ell_n|<1$ for all $n$. By
Lemma~\ref{lem:C}(ii) it follows that
\[
 [y^n]\log B(\rho y)=\frac{\zeta(2n)+\ell_n}{n}>0
 \qquad(n\ge1).\qedhere
\]
\end{proof}

\subsection{End of the proof}\label{sec:end}
We now derive a contradiction in each of the three cases of
Section~\ref{sec:factor}.

\begin{proof}[Proof of Theorem~\ref{thm:parity}]
We keep the notation of
Sections~\ref{sec:factor}--\ref{sec:infinity}.

\emph{Case} (I). Here $a\ne b$, so $q(0)=h_a-h_b\ne0$. By
Lemma~\ref{lem:C}(iii) the coefficient of $v^i$ in
$v\frac{d}{dv}\sqrt{C(v)}$ is positive for every $i\ge1$. By
Lemma~\ref{lem:odd} and \eqref{eq:leading}, we get
$\deg_T\delta O_{b,i}=i-1$ for $1\le i\le N-1$. Suppose that some
$G_i(\bO_b)$ is nonzero and let $i_0$ be the largest such index. Since
the $G_i(\bO_b)$ lie in $L$, the term of index $i_0$ in
\eqref{eq:deltaG} has degree $i_0-1$ in $T$ and all other terms have
smaller degree, which is absurd. Hence every $G_i(\bO_b)$ vanishes. By
Lemma~\ref{lem:coords} all partial derivatives of $G$ are then zero, so
$G$ is constant, as the characteristic is zero. This contradicts the
irreducibility of $G$.

\emph{Cases} (II) \emph{and} (III). By Lemmas~\ref{lem:C}(iii)
and~\ref{lem:positivity}, the coefficient of $v^i$ in each of the series
$v\,C'(-v)$ and $v\,C'(-v)/\sqrt{B(-v)}$ is nonzero for every $i\ge1$.
In case (III) we have $a\ne b$ and hence $q(0)\ne0$. By
Lemma~\ref{lem:even} and \eqref{eq:leading}, the derivatives
$\delta E_{b,i}$ in case (II), and $\partial E_{b,i}$ in case (III), have
degree exactly $2i-2\ge0$ in $X$ for $1\le i\le N$. If some $G_i(\bE_b)$
were nonzero, the left side of \eqref{eq:deltaG}, respectively of
\eqref{eq:partialG}, would have degree $2i_0-2\ge0$ in $X$, where $i_0$
is the largest such index. But the right side of \eqref{eq:deltaG} is
zero, and that of \eqref{eq:partialG} has negative degree in $X$ because
$G(\bE_b)$ lies in $L$. Hence every $G_i(\bE_b)$ vanishes, and $G$ is
constant as before. This contradiction completes the proof.
\end{proof}

\section{Formalization}\label{sec:lean}

Theorems~\ref{thm:linear} and~\ref{thm:parity} have been formalized in
Lean~4 \cite{Lean} with Mathlib \cite{Mathlib}, in a development of about
$4400$ lines that accompanies this paper. The algebraic independence of
the numbers \eqref{eq:zeta} enters as an explicit hypothesis \lean{hx},
which matches the conclusion of the theorem
\lean{Hoffman.\allowbreak algebraicIndependent\_\allowbreak pi\_\allowbreak oddZeta}
of the Lean development that accompanies \cite{OpenAI}. The formal
statements are
\begin{alltt}\small
theorem theoremA (hx : AlgebraicIndependent \(\Qbar\) oddZetaFamily) :
    Module.rank \(\Qbar\)
      (LinearMap.ker (Finsupp.linearCombination \(\Qbar\)
        (fun n : \(\N\) => iteratedDeriv n Complex.Gamma 1))) \(\le\) 1

theorem theoremB (hx : AlgebraicIndependent \(\Qbar\) oddZetaFamily) :
    \(\forall\) a b : \(\N\), 0 < a \(\to\) 0 < b \(\to\) \(\forall\) \(\varepsilon\) \(\delta\) : Bool,
      \(\neg\) AlgebraicIndependent \(\Qbar\) (parityFamily a \(\varepsilon\)) \(\to\)
      \(\neg\) AlgebraicIndependent \(\Qbar\) (parityFamily b \(\delta\)) \(\to\) a = b \(\land\) \(\varepsilon\) = \(\delta\)
\end{alltt}
Here $\Qbar$ abbreviates \lean{algebraicClosure}~$\Q$~$\C$, the field of
algebraic numbers inside $\C$, and \lean{oddZetaFamily} is the family
\eqref{eq:zeta}. In the first statement the kernel is that of the map
sending a finitely supported sequence $(c_n)_{n\ge0}$ to
$\sum_nc_n\Gamma^{(n)}(1)$. In the second, the family
\lean{parityFamily}~$a$~$\varepsilon$ is $\cE_a$ if $\varepsilon$ is
\lean{false}, and $\cO_a$ if $\varepsilon$ is \lean{true}. Lean reports
that both proofs depend only on \lean{propext}, \lean{Classical.choice}
and \lean{Quot.sound}, the three standard axioms of Mathlib.

\paragraph{Theorem~\ref{thm:linear}.}
The formal proof first derives \eqref{eq:loggamma}, in exponential form,
from Euler's limit formula for $\Gamma$ in Mathlib. It then replaces the
irreducibility argument of Section~\ref{sec:A} by an elimination that
avoids polynomial rings in several variables. Given two relations of
highest orders $n<n'$, necessarily with $n\ge1$, let $y$ be $\zeta(2)$ if
$n'=2$, and otherwise $\zeta(j)$ with $j$ the largest odd integer at most
$n'$. By
\eqref{eq:zeta}, $y$ is transcendental over the field $F$ generated over
$\Qbar$ by the numbers \eqref{eq:zeta} other than $\pi$, respectively
other than $\zeta(j)$. The relation of order $n'$ reads $A\,y=B$, where
$A$ and $B$ are polynomials in $\gamma$ over $F$, and $A$ is a nonzero
constant unless $n'\ge4$ is even, in which case $A$ is the value of the
first coefficient in \eqref{eq:slope}. If $A\ne0$, then $\gamma$ is
transcendental over $F$, whereas eliminating $y$ between the two
relations leaves a nonzero polynomial equation for $\gamma$ over $F$. If
$A=0$, then $\gamma$ is algebraic, and the relation of order $n'$ becomes
a polynomial in $\pi$ over the field generated by $\Qbar$ and the odd
zeta values, with a nonzero coefficient of $\pi^{n'}$. This contradicts
\eqref{eq:zeta}.

\paragraph{Theorem~\ref{thm:parity}.}
The formal proof follows Section~\ref{sec:B}, but it works with subfields
of $\C$ instead of the rings $R_N$, and it does not use the unit identity
of Lemma~\ref{lem:unit}. In place of Lemma~\ref{lem:coords} it proves the
following statements by a counting argument. If $\cO_a$ is algebraically
dependent, then $\zeta(2)$ is transcendental over the field $L$ generated
over $\Qbar$ by $\gamma$ and the entries of $\cO_a$. If $\cE_a$ is
algebraically dependent, then $\gamma$ is transcendental over the field
$L$ generated over $\Qbar$ by the entries of $\cE_a$. In both cases the
Taylor coefficients of $\Gamma(c-t)$ at $t=0$, for every integer
$c\ge1$, lie in $L(\zeta(2))$, respectively $L(\gamma)$, which is a field
of rational functions in one variable over~$L$. Given two dependent
families, the first therefore provides a derivation and the second a
notion of limit at infinity. Applying the derivation to a relation
$G(\bV)=0$ of minimal degree among the entries of the second family gives
\eqref{eq:deltaG}, respectively \eqref{eq:partialG} with right-hand side
zero. The coefficients $G_i(\bV)$ are constants for the limit, and the
argument concludes as in
Sections~\ref{sec:infinity}--\ref{sec:end}. Derivatives and limits in a
field $L(Y)\subset\C$ are defined through representatives $P(Y)/Q(Y)$.
The positivity of Lemma~\ref{lem:positivity} is derived from the
generating series of the Bernoulli numbers in Mathlib, with the estimates
$\zeta(2n)\ge1$ and $\pi<3.15$.

\paragraph{Scope.}
The development also proves that a relation of highest order at least two
forces $\gamma$ to be transcendental (Section~\ref{sec:open}), and that at
every integer $a\ge1$ at least one of $\cE_a$ and $\cO_a$ is algebraically
independent. The development of \cite{OpenAI} targets a different version
of Lean and Mathlib, and we have not compiled the two together. Within
Lean, both theorems are therefore established relative to the hypothesis
\lean{hx}.

\section{Euler's constant and open problems}\label{sec:open}

Theorems~\ref{thm:linear} and~\ref{thm:parity} hold \emph{with at most one
exception}. Statements of this shape are familiar around Euler's
constant. Murty and Saradha showed that $\gamma$ and a value of the
digamma function at a rational non-integer argument cannot both be
algebraic \cite{MS07}, and that at most one of the infinitely many
Euler--Lehmer constants is algebraic \cite{MS10}. Removing the possible
exception seems to require new information about $\gamma$ itself. For
Theorem~\ref{thm:linear} this can be made precise.

Since $\Gamma'(1)=-\gamma$, a relation of highest order one exists if and
only if $\gamma$ is algebraic. Theorem~\ref{thm:linear} therefore leaves
three scenarios, of which exactly one holds:
\begin{enumerate}
\item[\textup{(a)}] there is no relation, that is, the numbers
 $1,\Gamma'(1),\Gamma''(1),\ldots$ are linearly independent over $\Qbar$;
\item[\textup{(b)}] $\gamma$ is algebraic, and every relation is a
 multiple of $\gamma+\Gamma'(1)=0$;
\item[\textup{(c)}] $\gamma$ is transcendental, and every relation is a
 multiple of a single relation of highest order at least two.
\end{enumerate}
Thus $\gamma$ is transcendental in scenarios (a) and (c). In particular,
exhibiting one relation of highest order at least two would prove that
$\gamma$ is transcendental. We do not know how to exclude any of the
three scenarios.

\begin{problem}[Euler's constant]\label{prob:gamma}
Prove that $\gamma$ is irrational. Prove that $\gamma$ is transcendental.
Equivalently, show that $1$ and $\Gamma'(1)$ are linearly independent
over $\Q$, respectively over $\Qbar$.
\end{problem}

Neither statement is known; see the survey of Lagarias \cite{Lagarias}.

\begin{problem}[No linear relation]\label{prob:linear}
Prove that $1,\Gamma'(1),\Gamma''(1),\ldots$ are linearly independent
over $\Qbar$. Short of this, exclude scenario \textup{(c)} above without settling
Problem~\ref{prob:gamma}.
\end{problem}

The first part of Problem~\ref{prob:linear} contains the transcendence of
$\gamma$, since it excludes scenario (b).

\begin{problem}[No exceptional family]\label{prob:parity}
Prove that all the families $\cE_a$ and $\cO_a$, $a\ge1$, are
algebraically independent over $\Qbar$.
\end{problem}

\begin{problem}[Euler's constant and the zeta values]\label{prob:joint}
Prove that $\gamma,\pi,\zeta(3),\zeta(5),\ldots$ are algebraically
independent over $\Qbar$. Equivalently, by \eqref{eq:zeta}, prove that
$\gamma$ is transcendental over the field generated by $\pi$ and the odd
zeta values.
\end{problem}

A solution of Problem~\ref{prob:joint} would settle the three previous
problems. Indeed, the kernel of $\ev$ on $K_N[X]$ in the proof of
Lemma~\ref{lem:associates} would then be zero, so $\ev$ would be
injective on every $R_N$. The polynomials $P_n$ are linearly independent,
being nonzero of distinct weights by Lemma~\ref{lem:P}, and the entries
of each tuple $\bE_a$ and $\bO_a$ are algebraically independent by
Lemma~\ref{lem:coords}. Their values would inherit these properties.

Problem~\ref{prob:joint} can also be stated in terms of $\Gamma$ alone.
By \eqref{eq:P} and \eqref{eq:eval}, for every $N\ge1$,
\[
 \Q\bigl(\Gamma'(1),\Gamma''(1),\ldots,\Gamma^{(2N)}(1)\bigr)
 =\Q\bigl(\gamma,\pi^2,\zeta(3),\zeta(5),\ldots,\zeta(2N-1)\bigr).
\]
By \eqref{eq:zeta} this field has transcendence degree $N$ or $N+1$ over
$\Q$, and Problem~\ref{prob:joint} asks to show that it is $N+1$ for
every $N$.

\begin{problem}[Other arguments]\label{prob:rational}
Extend Theorems~\ref{thm:linear} and~\ref{thm:parity} to the derivatives
of\/ $\Gamma$ at rational arguments.
\end{problem}

At a rational non-integer argument the Taylor coefficients of
$\log\Gamma$ involve logarithms of algebraic numbers and values of
Hurwitz zeta functions, so \eqref{eq:zeta} no longer suffices. For
instance $\Gamma'(1/2)/\Gamma(1/2)=-\gamma-2\log2$.

\paragraph{AI disclosure.}
We used ChatGPT to develop and check the proofs and to draft this paper.
The Lean formalization of Section~\ref{sec:lean} and the final
typesetting were produced with Claude.


\begin{thebibliography}{9}

\bibitem{DLMF}
NIST, \emph{Digital Library of Mathematical Functions},
\href{https://dlmf.nist.gov/5.5.E1}{(5.5.1)},
\href{https://dlmf.nist.gov/5.5.E3}{(5.5.3)} and
\href{https://dlmf.nist.gov/5.8.E2}{(5.8.2)}.

\bibitem{Lagarias}
J.~C.~Lagarias,
\href{https://doi.org/10.1090/S0273-0979-2013-01423-X}{\emph{Euler's
constant: Euler's work and modern developments}},
Bull. Amer. Math. Soc. (N.S.) \textbf{50} (2013), no.~4, 527--628.

\bibitem{Mathlib}
The mathlib Community,
\href{https://doi.org/10.1145/3372885.3373824}{\emph{The Lean
mathematical library}}, in Proceedings of the 9th ACM SIGPLAN
International Conference on Certified Programs and Proofs (CPP~2020),
ACM, 2020, pp.~367--381.

\bibitem{Lean}
L.~de~Moura and S.~Ullrich,
\href{https://doi.org/10.1007/978-3-030-79876-5_37}{\emph{The Lean~4
theorem prover and programming language}}, in Automated Deduction --
CADE~28, Lecture Notes in Comput. Sci. \textbf{12699}, Springer, 2021,
pp.~625--635.

\bibitem{MS07}
M.~R.~Murty and N.~Saradha,
\href{https://doi.org/10.1016/j.jnt.2006.09.017}{\emph{Transcendental
values of the digamma function}},
J. Number Theory \textbf{125} (2007), no.~2, 298--318.

\bibitem{MS10}
M.~R.~Murty and N.~Saradha,
\href{https://doi.org/10.1016/j.jnt.2010.07.004}{\emph{Euler--Lehmer
constants and a conjecture of Erd\H{o}s}},
J. Number Theory \textbf{130} (2010), no.~12, 2671--2682.

\bibitem{OpenAI}
OpenAI,
\href{https://github.com/openai/math/blob/0a7d702ba75db81ba09de7600adeefcd637588c1/preprints/Algebraic-independence-of-odd-zeta-values-December-11-2026/paper.pdf}{\emph{Algebraic
independence of odd zeta values}},
preprint, December~11, 2026 edition.

\bibitem{Rivoal}
T.~Rivoal,
\href{https://doi.org/10.1090/S0002-9947-09-04905-8}{\emph{Rational
approximations for values of derivatives of the Gamma function}},
Trans. Amer. Math. Soc. \textbf{361} (2009), no.~11, 6115--6149.

\end{thebibliography}
\end{document}